\documentclass[12pt,a4paper]{amsart}
\usepackage[english]{babel}
\usepackage[T1]{fontenc}
\usepackage{fancyhdr}
\usepackage{appendix}
\usepackage{amssymb,amscd,amsxtra,calc}
\usepackage{mathrsfs}

\usepackage{multirow}
\usepackage[all]{xy}
\usepackage{longtable}
\usepackage[colorlinks=true,linkcolor=blue,anchorcolor=blue,citecolor=blue,pagebackref,linktocpage]{hyperref}
\usepackage{cleveref}
\usepackage{tikz}
\theoremstyle{plain}
    \newtheorem{thm}{Theorem}[section]

     \newtheorem{conjecture}[thm]{Conjecture}
    \newtheorem{corollary}[thm]{Corollary}
    \newtheorem{example}[thm]{Example}
    \newtheorem{lemma}[thm]{Lemma}
    \newtheorem{proposition}[thm]{Proposition}
    \newtheorem{question}[thm]{Question}
     
    \newtheorem{theorem}[thm]{Theorem}

\theoremstyle{definition}
    \newtheorem{definition}[thm]{Definition}

    \newtheorem*{notation*}{Notation and Terminology}
      
    \newtheorem{remark}[thm]{Remark}
    \newtheorem*{ack}{Acknowledgments}
\theoremstyle{remark}

\newcommand{\arxiv}[1]{\href{https://arxiv.org/abs/#1}{{\tt arXiv:#1}}}

\newcommand{\bP}{\mathbb{P}}
\newcommand{\bQ}{\mathbb{Q}}
\newcommand{\bR}{\mathbb{R}}
\newcommand{\bC}{\mathbb{C}}

\newcommand{\bZ}{\mathbb{Z}}
\newcommand{\bF}{\mathbb{F}}

\newcommand{\OO}{\mathcal{O}}

\newcommand{\id}{\operatorname{id}}

\newcommand{\NE}{\overline{\operatorname{NE}}}
\newcommand{\Nef}{\operatorname{Nef}}

\newcommand{\NS}{\operatorname{NS}}

\newcommand{\Jac}{\operatorname{Jac}}
\newcommand{\Pic}{\operatorname{Pic}}

\newcommand{\red}{\mathrm{red}}

\newcommand{\mstriangle}[1]{
\begin{tikzpicture}[x=0.3cm,y=0.3cm]
\draw (-0.4,-0.433) -- (1.4,-0.433);
\draw (-0.2,-0.7794) -- (0.7,0.7794);
\draw (1.2,-0.7794) -- (0.3,0.7794);
\end{tikzpicture}
}
\newcommand{\mssharp}[1]{
\begin{tikzpicture}[x=0.3cm,y=0.3cm]
\draw (-0.8,-0.5) -- (0.8,-0.5);
\draw (-0.8,0.5) -- (0.8,0.5);
\draw (-0.5,-0.8) -- (-0.5,0.8);
\draw (0.5,-0.8) -- (0.5,0.8);
\end{tikzpicture}
}

\makeatletter

\newcommand{\Rmnum}[1]{\expandafter\@slowromancap\romannumeral #1@}
\makeatother

\title[Linear systems and bounded cohomology on surfaces]
{Growth of linear systems and bounded cohomology on surfaces}
\author{Antonio Laface}
\address{Departamento de Matem\'atica, Universidad de Concepci\'on,
Casilla 160-C, Concepci\'on, Chile}
\email{\href{mailto:alaface@udec.cl}{alaface@udec.cl}}

\author{Sichen Li}
\address{School of Mathematics, East China University of Science and
Technology, Shanghai 200237, P. R. China}
\email{\href{mailto:sichenli@ecust.edu.cn}{sichenli@ecust.edu.cn}}


\begin{document}
\begin{abstract}
Let $X$ be a smooth complex projective surface and $D$ a nonzero
effective nef divisor with $D^2=0$. For every divisor $B$, we
obtain uniform estimates for the growth of $h^0(B+nD+P)$ as
$P$ varies in $\Pic^0(X)$. In particular, for each fixed $P$,
the first differences are eventually periodic with a period
depending only on $D$. Suppose that the
closed Mori cone of $X$ is generated by finitely many curves.
Using uniform growth estimates, we show that the pairs
$(h^0(C),h^1(C))$ lie on finitely many affine lines defined
over $\bQ$ as $C$ runs through the integral curves on $X$.
If, in addition, $q(X)=0$, then $X$ satisfies the bounded
cohomology property (BCP). The hypothesis on irregularity is
essential. We construct a smooth projective family of canonically
polarized surfaces with $q=\rho=2$ over a Zariski open subset
of an elliptic curve. The nef and Mori cones remain constant,
whereas the BCP holds precisely over the torsion points.
\end{abstract}
\maketitle

\tableofcontents
\section{Introduction}

We work over $\bC$. By a surface we mean a smooth projective surface
and by a curve an integral curve. For a divisor $D$ on a surface $X$,
we write $h^i(D)=h^i(X,\OO_X(D))$ and $\chi(D)=\chi(X,\OO_X(D))$.
We call $D$ \emph{isotropic} if $D^2=0$.

\subsection{Growth of linear systems}
A classical problem of Zariski concerns the growth of $h^0(nD)$.
For an effective divisor $D$, Cutkosky and Srinivas~\cite{CS93}
proved that $h^0(nD)$ is eventually the sum of a polynomial and
a periodic function. In particular, the Poincar\'e series
$\sum_{n\geq0}h^0(nD)t^n$ is rational. We consider the effect
of adding a fixed divisor $B$ to $nD$ when $D$ is nonzero,
effective, isotropic and nef.

Even when $\kappa(D)=0$, so that $|nD|=\{nD\}$ for every
$n\geq1$, the dimension of $|B+nD|$ may grow linearly.
Indeed, $h^2(B+nD)=0$ for $n\gg0$, and Riemann--Roch gives
\[
 h^0(B+nD)-h^1(B+nD)=\chi(B)+n\left(B\cdot D-\tfrac12 K_X\cdot D\right).
\]
If $2B\cdot D>K_X\cdot D$, this gives a positive linear lower
bound for $h^0(B+nD)$. If $2B\cdot D<K_X\cdot D$, then
$h^1(C)-h^0(C)$ grows linearly with $n$ for curves $C\in|B+nD|$.
A bound $h^1(C)\leq c_Xh^0(C)$ thus forces $h^0(C)$ to grow at
least linearly in this range.

Twisting by $P\in\Pic^0(X)$ preserves $\chi(B+nD)$ but may
change the dimension of $|B+nD|$. Since $P$ may vary with $n$,
we seek estimates uniform in $P$.

\begin{theorem}\label{thm:growth}
Let $D$ be a nonzero effective isotropic nef divisor on a surface $X$.
Let $Z=D_{\red}$ and let $G$ be the Zariski closure of
$\langle\OO_Z(D)\rangle$ in $\Pic^0(Z)$. Set $r=r(D)=[G:G^0]$
and $A=rD$. For a divisor $B$ on $X$, put
\[
 H_n(P)=h^0(B+nD+P),\qquad P\in T:=\Pic^0(X).
\]
There exist an upper semicontinuous function $d\colon T\to\bZ_{\geq0}$
with finite image and positive integers $M,K$ depending only on $B,D$
such that the following hold for every $P\in T$.
\begin{enumerate}
\item $\displaystyle\left|H_n(P)-\frac{n}{r}d(P)\right|\leq M$
for every $n\geq0$.
\item $\displaystyle\sum_{j\geq0}\left|H_{j+r}(P)-H_j(P)-d(P)\right|
\leq M$.
\item A single thickening $KA$ determines $d$ via the formula
\[
 d(P)=\left\lfloor\frac{1}{K}\min_{m\geq0}
 h^0\bigl(KA,\OO_{KA}(B+mA+P)\bigr)\right\rfloor .
\]
\end{enumerate}
\end{theorem}
Since $D$ is effective, $H_n(P)$ is nondecreasing in $n$.
By \textup{(1)}, for fixed $P$ it eventually stabilizes if
$d(P)=0$ and grows linearly with slope at least $1/r$ otherwise.
Part~\textup{(3)} determines the open set $\{P:d(P)=0\}$ from
a single thickening of $D$ (see Remark~\ref{rem:zero-slope}).
The uniform error bound in \textup{(1)} rules out unbounded
sublinear growth even when the twist varies. Indeed, for any
sequence $(P_n)$ in $T$,
\[
 H_n(P_n)=o(n)\quad\Longrightarrow\quad H_n(P_n)=O(1).
\]
The proof uses a uniform version of the dynamical Mordell--Lang
theorem for translations on commutative algebraic groups
(Lemma~\ref{lem:uniform-orbit}).

By \textup{(2)}, there are at most $M$ indices $n$ for which
$H_{n+r}(P)-H_n(P)\ne d(P)$. The last such index may nevertheless
be arbitrarily large as $P$ varies
(see Remark~\ref{rem:exceptional-index}).
For each fixed $P$, the first differences of $H_n(P)$ are
therefore eventually $r$-periodic and
\[
 (1-t)(1-t^r)\sum_{n\geq0}H_n(P)t^n\in\bZ[t].
\]
In contrast, Laface and Li~\cite{LL27} construct a smooth rational
surface with an ample divisor $B$ and big and nef divisors $D_1,D_2$
for which $\sum_{m,n\geq0}h^0(B+mD_1+nD_2)s^mt^n$ is not rational,
disproving a conjecture of Chen and Elizondo~\cite[Conjecture~1.4]{CE20}.

\subsection{Bounded cohomology property}
On the blow-up of $\bP^2$ at finitely many very general points,
the SHGH conjecture predicts that $h^1(C)=0$ for every curve
$C$~\cite[Conjecture~2.5.1]{Bauer et al. 2012}. Replacing this
vanishing by a linear bound for $h^1(C)$ in terms of $h^0(C)$
leads to the following property
(cf.~\cite[Conjecture~2.5.3]{Bauer et al. 2012}).

\begin{definition}\label{def:BCP}
A surface $X$ satisfies the \emph{bounded cohomology property} (BCP)
if there exists $c_X>0$ such that $h^1(C)\leq c_Xh^0(C)$ for every
curve $C$ on $X$.
\end{definition}

The following consequence of the SHGH conjecture remains open.

\begin{conjecture}\label{conj:SHGH-BCP}
The blow-up of $\bP^2$ at $r\geq10$ very general points satisfies the BCP.
\end{conjecture}

The bounded negativity conjecture (BNC) asserts that for every
surface $X$ there exists a constant $b_X\geq0$ such that
$C^2\geq-b_X$ for every curve $C$ on $X$
(cf.~\cite[Conjecture~1.1]{BHKKMRS13}).
Ciliberto et al.~\cite{Ciliberto et al. 2017} proved that the
BCP implies the BNC and asked which surfaces satisfy the BCP.
This problem has been studied for surfaces of Picard number
two~\cite{Li21,Li23,Li26a,Li26c} and for Jacobian elliptic
surfaces~\cite{LL26,Li26b}.
Much of this work concerns surfaces whose closed Mori cone
$\NE(X)$ is generated by finitely many curves. Mori dream
surfaces have this property and every nef divisor on them is
semiample. Hua and Li~\cite[Theorem~1.9]{HL27} proved the BCP
for Mori dream surfaces and asked whether the condition on
$\NE(X)$ alone suffices.

\begin{question}\label{que:polyhedral-BCP}
\textup{\cite[Question~1.7]{HL27}}
Does every smooth projective surface whose closed Mori cone is
generated by finitely many curves satisfy the BCP?
\end{question}

When $q(X)=0$ and $\NE(X)$ is rational polyhedral,
Theorem~\ref{thm:ntype} reduces the BCP to a linear lower bound
for $h^0(B+nD)$ along certain translates of isotropic nef rays.
If finitely many curves generate $\NE(X)$, each such $D$ has
an effective multiple $mD$. Within each residue class modulo $m$,
adding this divisor gives nested linear systems. If they contain
curves for infinitely many $n$, their dimensions cannot stabilize.
Theorem~\ref{thm:growth} then gives the required linear growth
and answers Question~\ref{que:polyhedral-BCP} affirmatively
for $q(X)=0$.

\begin{theorem}\label{thm:main}
Let $X$ be a smooth projective surface with $q(X)=0$.
If the closed Mori cone of $X$ is generated by finitely many curves,
then $X$ satisfies the BCP.
\end{theorem}
A closed Mori cone generated by finitely many curves is rational
polyhedral. The converse holds when $\rho(X)\geq3$
by~\cite[Proposition~2.3(2)]{CLTU}. Thus a surface with rational
polyhedral closed Mori cone satisfies the BCP if $q(X)=0$ and
$\rho(X)\geq3$, or if $X$ is rational
(Corollary~\ref{cor:rational}). Theorem~\ref{thm:main} also
settles the problem on semistable Jacobian elliptic surfaces
posed in~\cite[Problem~1.9(2)]{LL26} (see Example~\ref{ex:elliptic}).

Geometrically, the BCP asks whether all the points
$(h^0(C),h^1(C))$ lie on or below a fixed line through the
origin. For the surfaces in Question~\ref{que:polyhedral-BCP},
the uniform estimates in Theorem~\ref{thm:growth} give the
following description even when the BCP fails.

\begin{theorem}\label{thm:lines-intro}
Let $X$ be a smooth projective surface whose closed Mori cone
is generated by finitely many curves. Then the set
\[
 \{(h^0(C),h^1(C)): C\subset X\text{ a curve}\}
\]
is contained in a finite union of affine lines defined over $\bQ$.
\end{theorem}

It follows that every finite accumulation point of $h^1(C)/h^0(C)$
is the slope of one of these lines (Corollary~\ref{prop:ratios}).
Moreover, the BCP fails precisely when some vertical line contains
infinitely many distinct pairs $(h^0(C),h^1(C))$
(Corollary~\ref{prop:fixed-h0}).

\subsection{The role of irregularity}

The hypothesis $q(X)=0$ in Theorem~\ref{thm:main} is essential.
For $q(X)>0$, the BCP still holds if $\NE(X)$ is rational
polyhedral and every extremal ray of $\Nef(X)$ contains a divisor
of positive Iitaka dimension (Corollary~\ref{cor:movable}).
On the ruled surfaces $\bP_Y(\OO_Y\oplus L)$, the closed Mori
cone is independent of $L\in\Pic^0(Y)$ for fixed $Y$, whereas
the BCP may depend on whether $L$ is torsion. Some of these
surfaces admit smooth ample curves $C_n$ with $h^0(C_n)=2$
and $h^1(C_n)\to\infty$.
Example~\ref{ex:genus-three} shows that the simplicity
assumption in part~\textup{(2)} below cannot be omitted
in genus three.

\begin{theorem}\label{thm:ruled}
Let $Y$ be a smooth projective curve of genus $g$, let $L\in\Pic^0(Y)$
and set $X=\bP_Y(\OO_Y\oplus L)$. Then $\rho(X)=2$, $q(X)=g$ and
$\NE(X)$ is generated by the classes of a minimal section $S$ and
a fiber $F$.
\begin{enumerate}
\item If $g\leq2$ or $L$ is torsion, then $X$ satisfies the BCP.
\item If $\Jac(Y)$ is simple, then $X$ satisfies the BCP if and
only if $g\leq3$ or $L$ is torsion.
\item Suppose $g\geq4$ and $\langle L\rangle$ is Zariski dense in
$\Pic^0(Y)$. For each $\lceil g/2\rceil\leq b\leq g-2$ and every
$n\gg0$ there is a smooth ample curve $C_n\equiv nS+bF$ with
\[
 h^0(C_n)=2,\qquad h^1(C_n)=2+(g-1-b)(n+1).
\]
\end{enumerate}
\end{theorem}
The ruled surfaces in Theorem~\ref{thm:ruled} with $g=2$
all satisfy the BCP. Their double covers need not.
Extending Koll\'ar's construction~\cite[Section~3.1]{Bauer et al. 2012}
to these surfaces, we obtain counterexamples to
Question~\ref{que:polyhedral-BCP} with ample canonical class
and closed Mori cone generated by two curves.

\begin{theorem}\label{thm:cover}
Let $\pi\colon X\to Y$ be as in Theorem~\ref{thm:ruled} with $g=2$
and $S$ the section defined by the quotient onto $L$.
Set $B=3S+\pi^*M$ for $M\in\Pic^5(Y)$. Let $f\colon V\to X$ be the
double cover determined by $B$ and a smooth $R\in|2B|$.
Then $K_V$ is ample, $K_V^2=28$, $\chi(\OO_V)=11$, $p_g(V)=12$
and $q(V)=2$.
\begin{enumerate}
\item If $L$ is nontorsion, then for every $n\gg0$ there is a
smooth ample curve $C_n\equiv f^*(nS+F)$ with
\[
 h^0(C_n)=2,\qquad h^1(C_n)=5n-8.
\]
In particular, $V$ fails the BCP for every smooth $R$.
\item If $\rho(V)=2$, then $V$ satisfies the BCP if and only if
$L$ is torsion. For each fixed $L$ and very general $R$, we have
$\rho(V)=2$ and $\NE(V)$ is generated by the curves $f^*S$ and
$f^*F$, where $F$ is a general fiber.
\end{enumerate}
\end{theorem}

The exceptional locus of branch divisors in
Theorem~\ref{thm:cover}\textup{(2)} may depend on $L$.
Nevertheless, we can vary $L$ and the branch divisor together
so that every double cover in the family has Picard number two.

\begin{corollary}\label{cor:family}
There exist an elliptic curve $A$, a Zariski open subset
$U\subseteq A$ containing $A_{\mathrm{tors}}$ and a smooth projective
family $\mathcal V\to U$ of canonically polarized surfaces as in
Theorem~\ref{thm:cover} such that $\rho(V_a)=2$ for every $a\in U$
and
\[
 \{a\in U(\bC): V_a\text{ satisfies the BCP}\}=A_{\mathrm{tors}}.
\]
Write $f_a\colon V_a\to X_a$ for the double covers. In the bases
$[f_a^*S_a],[f_a^*F_a]$ of $\NS(V_a)_{\bQ}$, the intersection form,
the nef cone and the closed Mori cone are independent of $a$.
The BCP locus is analytically dense and not constructible.
\end{corollary}

\smallskip
The paper is organized as follows.
In Section~\ref{sec:growth} we prove Theorem~\ref{thm:growth}.
In Section~\ref{sec:ntype} we characterize the BCP in terms of
curves of $n$-type and prove Theorem~\ref{thm:main}. We then
deduce Theorem~\ref{thm:lines-intro} from the corresponding
result for nef divisors. Section~\ref{sec:ruled-covers} begins
with the proofs of Theorems~\ref{thm:ruled} and~\ref{thm:cover}.
We then construct the family of double covers in
Corollary~\ref{cor:family} and conclude with a family of ruled
surfaces over a complete elliptic curve.

\begin{ack}
Antonio Laface was partially supported by Proyecto FONDECYT
Regular No.~1230287.
\end{ack}
\smallskip\noindent\textbf{AI disclosure.}
The authors used ChatGPT (OpenAI) to assist in preparing the
manuscript, developing and checking arguments, and constructing
examples. The authors take full responsibility for the content
of the paper.

\section{Uniform growth of linear systems}\label{sec:growth}

\subsection{A uniform bound for intersections with a cyclic group}

The cohomology jumping loci in the proof of
Theorem~\ref{thm:growth} vary with $P\in\Pic^0(X)$.
For a fixed proper closed subset, finiteness of its intersection
with a Zariski dense cyclic subgroup follows from
Cutkosky and Srinivas~\cite[Theorem~7]{CS93}.
For a uniform bound we adapt the argument of Bell, Ghioca
and Satriano~\cite[Theorem~1.1]{BGS}.

\begin{lemma}\label{lem:uniform-orbit}
Let $G$ be a connected commutative algebraic group and let
$x\in G$ generate a Zariski dense subgroup. For a closed subset
$W\subseteq G\times T$, with $T$ of finite type over $\bC$,
there exists an integer $b$ such that
\[
 \#\{n\in\bZ:nx\in W_t\}\leq b
 \qquad\text{whenever } W_t\ne G.
\]
\end{lemma}

\begin{proof}
We may assume that $\dim G>0$ and that $T$ is affine.
Fix a finite affine open cover of $G$. For each chart $U$,
write a finite set of equations for $W\cap(U\times T)$ as
sums of products $f\,g$ with $f\in\OO(U)$ and $g\in\OO(T)$.
Let $f_1,\ldots,f_s$ be a basis of the span of the functions
$f$ so obtained. If $W_t\ne G$, some nonzero linear combination
of the $f_j$ vanishes on $W_t\cap U$ since $U$ is dense in $G$.

Choose a smooth group model $\mathcal G$ of $G$ over a finitely
generated $\bZ$-subalgebra $R\subseteq\bC$ over which $x$,
the affine cover and the $f_j$ are defined.
By~\cite[Lemma~3.1]{Bell06}, there exists an embedding
$R[1/2]\hookrightarrow\bZ_p$ for some odd prime $p$.
Let $m$ be the order of the reduction $\bar x$ of $x$ in
$\mathcal G(\bF_p)$. Fix $0\leq i<m$ and choose a chart $U$
containing $i\bar x$, the common reduction of the points
$(i+mn)x$ for $n\in\bZ$. Since translation $\tau$ by $mx$
reduces to the identity modulo $p$, it preserves $U$ modulo
$p^a$ for every $a\geq1$. Indeed, the reductions modulo $p^a$
have the same underlying topological space as the special fiber.
Thus $\tau$ induces an automorphism
$\tau^*$ of the $p$-adically completed coordinate ring $A$
of $U_{\bZ_p}$ acting trivially on $A/pA$. Setting
$\Delta=\tau^*-\id$, we obtain $\Delta(A)\subseteq pA$
and hence $\Delta^k(A)\subseteq p^kA$ for every $k\geq1$.
Since $v_p(k!)\leq k/(p-1)$, we have
\[
 F_j(z):=\sum_{k\geq0}\binom{z}{k}(\Delta^k f_j)(ix)
 \in\bQ_p\langle z\rangle.
\]
As $\Delta$ is nilpotent modulo every power of $p$, the binomial
expansion of $(\id+\Delta)^n$ gives
$F_j(n)=f_j((i+mn)x)$ for every $n\in\bZ$.

Since the $m$ progressions are translates of one another and
their union is dense in the irreducible group $G$, each is
dense. Thus the matrix $M=(f_j((i+mn)x))_{n,j}$ has rank $s$
over $\bC$. Since its entries lie in $\operatorname{Frac}(R)$,
every submatrix of $M$ has the same rank over $\bC$ and $\bQ_p$.
In particular, the $F_j$ are linearly independent over $\bQ_p$.
The unit sphere of their span for the Gauss norm is compact,
so the coefficients tend uniformly to zero on it.
Strassmann's theorem therefore gives a common bound $b_i$ for
the number of zeros in $\bZ_p$ of any nonzero element of this
span. If $W_t\ne G$, the rows of $M$ corresponding to
$(i+mn)x\in W_t$ have rank less than $s$ over $\bC$, hence
also over $\bQ_p$. Thus some nonzero linear combination of
the $F_j$ over $\bQ_p$ vanishes at all such $n$, so there
are at most $b_i$ such integers. Taking
$b=\sum_{i=0}^{m-1}b_i$ proves the lemma.
\end{proof}

\subsection{The period and the growth estimates}\label{sec:period}

We keep the notation of Theorem~\ref{thm:growth}. Since $D$ is
nef and $D^2=0$, it is orthogonal to each component of
$Z=D_{\red}$. Thus $\OO_Z(D)\in\Pic^0(Z)$. The next lemma
shows that the period $r$ determined on $Z$ suffices for
every thickening $kA$, where $A=rD$.

\begin{lemma}\label{lem:period}
For every $k\geq1$, the Zariski closure $G_k$ of
$\langle\OO_{kA}(A)\rangle$ in $\Pic^0(kA)$ is connected.
\end{lemma}

\begin{proof}
Let $\mathcal I$ be the ideal sheaf of $Z$ in $kA$.
Since $Z=(kA)_{\red}$, $\mathcal I$ is nilpotent and the
logarithm identifies $1+\mathcal I$ with $\mathcal I$.
Global units on $Z$ are constant on each connected component
and hence lift to $kA$. As $H^2(kA,\mathcal I)=0$, the exact
sequence of units gives
\[
 0\longrightarrow H^1(kA,\mathcal I)\longrightarrow\Pic(kA)
 \longrightarrow\Pic(Z)\longrightarrow0.
\]
Since the kernel is a vector group, the inverse image of
$\Pic^0(Z)$ is $\Pic^0(kA)$.

The image of $G_k$ under restriction is closed and hence
equals the Zariski closure of $\langle\OO_Z(A)\rangle$,
which is $rG$. Since multiplication by $r$ kills $G/G^0$
and is surjective on $G^0$, we have $rG=G^0$.
The kernel of $G_k\to G^0$ is a closed subgroup of a vector
group, hence connected in characteristic zero.
Thus $G_k$ is connected.
\end{proof}

\begin{proof}[Proof of Theorem~\ref{thm:growth}]
For $n\geq1$, the difference $H_{nr}(P)-H_{(n-1)r}(P)$ is the
dimension of the space of sections of $\OO_A(B+nA+P)$ extending
to $X$. We show that, apart from a uniformly bounded number of
indices $n$, it suffices to extend them to a single thickening $KA$.

\smallskip
\noindent
\textbf{Step 1. Ranks of restriction maps.}\quad
For $k\geq1$, $n\in\bZ$ and $P\in T$, put
\[
\begin{aligned}
 F_k(n,P)&=h^0(kA,\OO_{kA}(B+nA+P)),\\
 c_k(P)&=\min_{Q\in G_k}h^0(kA,\OO_{kA}(B+P)\otimes Q),
\end{aligned}
\]
and set $F_0=c_0=0$. By semicontinuity, applied fppf locally
on the Picard scheme~\cite{Kleiman}, the function under the
minimum is upper semicontinuous on $G_k\times T$. For each
integer $u\geq1$, let $W_u$ be the closed locus where this
function is at least $u$. Since $G_k\times T$ is of finite
type, only finitely many $W_u$ are nonempty. Moreover,
$c_k(P)\geq u$ precisely when $(W_u)_P=G_k$, so $c_k$ is
upper semicontinuous. By Lemma~\ref{lem:period}, $G_k$ is connected.
Apply Lemma~\ref{lem:uniform-orbit} to these loci with
$x=\OO_{kA}(A)$ and let $b_k$ be a common bound.
For $u=c_k(P)+1$, the fiber $(W_u)_P$ is a proper closed
subset of $G_k$. Hence
\begin{equation}\label{eq:generic}
 \#\{n\in\bZ:F_k(n,P)>c_k(P)\}
 =\#\{n\in\bZ:nx\in(W_u)_P\}\leq b_k.
\end{equation}
In particular, $c_k(P)=\min_{m\geq0}F_k(m,P)$.

Let $V_k(n,P)$ be the space of sections of $\OO_A(B+nA+P)$
extending to $kA$. By the restriction sequence,
\[
 \dim V_k(n,P)=F_k(n,P)-F_{k-1}(n-1,P).
\]
For fixed $k$ and $P$, this equals $d_k(P):=c_k(P)-c_{k-1}(P)$
for $n\gg0$ by \eqref{eq:generic}. Since
$V_{k+1}(n,P)\subseteq V_k(n,P)$, we have
$c_1(P)=d_1(P)\geq d_2(P)\geq\cdots\geq0$.
Let $d(P)$ be the eventual value of this sequence of integers.

\smallskip
\noindent
\textbf{Step 2. Proof of (3).}\quad
We now show that the ranks $d_k(P)$ stabilize uniformly in $P$.
Their averages $c_k(P)/k$ decrease to $d(P)$. Thus for each integer $u\geq1$,
\[
 \{P:d(P)\geq u\}=\bigcap_{k\geq1}\{P:c_k(P)\geq ku\}.
\]
Hence $d$ is upper semicontinuous and, by Step~1, has finite
image. For each $u$ the closed sets on the right form a
descending chain. By Noetherianity, these chains stabilize
at a common index $K$ for $1\leq u\leq1+\max_T c_1$.
Taking $u=d(P)+1$ gives
\[
 d(P)\leq d_K(P)\leq c_K(P)/K<d(P)+1.
\]
Since $d_K(P)$ is an integer,
\begin{equation}\label{eq:zerolocus}
 d_K(P)=d(P)=\left\lfloor c_K(P)/K\right\rfloor,\qquad
 \{P:d(P)=0\}=\{P:c_K(P)<K\}.
\end{equation}
Part~\textup{(3)} follows from $c_K(P)=\min_{m\geq0}F_K(m,P)$.

\smallskip
\noindent
\textbf{Step 3. Proof of (1) and (2).}\quad
Put $h_j=H_{jr}(P)$ for $j\geq0$ and $\delta_j=h_j-h_{j-1}$
for $j\geq1$. Since restriction from $X$ to $A$ factors through
$KA$, we have
\[
 0\leq\delta_j\leq s_j:=\dim V_K(j,P)\leq F_1(j,P).
\]
By \eqref{eq:generic} and \eqref{eq:zerolocus}, $s_j=d(P)$
except for at most $b_K+b_{K-1}$ indices $j$, where $b_0=0$.
Since $F_1(j,P)$ is uniformly bounded,
$\sum_{j\geq1}|s_j-d(P)|\leq C$ for some $C$ independent of $P$.
The sections extending to $X$ form a subspace of $V_K(j,P)$
of codimension $s_j-\delta_j$. To bound the sum of these
codimensions, we restrict to $nA$ and obtain
\[
 h_n-h_0\geq F_n(n,P)-h^1(B+P)\geq nd(P)-h^1(B+P),
\]
since $F_n(n,P)\geq c_n(P)\geq nd(P)$. Hence
\[
 0\leq\sum_{j=1}^n(s_j-\delta_j)
 \leq nd(P)+C-(h_n-h_0)\leq C+h^1(B+P).
\]
Since $h^1(B+P)$ is bounded on $T$, only a uniformly bounded
number of these codimensions can be positive. The triangle
inequality gives
\[
 \sum_{j\geq1}|\delta_j-d(P)|\leq 2C+h^1(B+P).
\]

Summing the $\delta_j$ and using the boundedness of $h_0$ on
$T$, we obtain $h_j=jd(P)+O(1)$ uniformly in $P$. If $n=jr+i$
with $0\leq i<r$, then $h_j\leq H_n(P)\leq h_{j+1}$ since $D$
is effective. As $d$ is bounded, this proves \textup{(1)}.
For \textup{(2)}, apply the same argument with $B+iD$ in place
of $B$. The eventual rank is still $d(P)$ since
$H_{jr+i}(P)/j\to d(P)$ by \textup{(1)}. Thus
\[
 \sum_{j\geq0}|H_{(j+1)r+i}(P)-H_{jr+i}(P)-d(P)|\leq C_i
\]
for some $C_i$ independent of $P$. Summing over $0\leq i<r$
gives part~\textup{(2)}.
\end{proof}

\begin{remark}\label{rem:elementary}
For fixed $P$ and $k$, Lemma~\ref{lem:period} and
\cite[Theorem~7]{CS93} give $F_k(n,P)=c_k(P)$ for all but
finitely many $n$. For each $P$, this suffices to prove the
eventual periodicity of $H_{n+1}(P)-H_n(P)$ without
Lemma~\ref{lem:uniform-orbit}.

If $\OO_Z(D)$ is trivial, then $r=1$ and $G_k$ lies in the
vector group $\ker(\Pic(kD)\to\Pic(Z))$. If $x=\OO_{kD}(D)$
is trivial, \eqref{eq:generic} is immediate. Otherwise $G_k$
is the line spanned by $x$. Identifying this line with
$\mathbb A^1$ via $t\mapsto tx$, we obtain \eqref{eq:generic}
by bounding the degrees in $t$ of the equations defining the
$W_u$ on a finite affine cover of $T$.
\end{remark}

\section{Criteria for bounded cohomology}\label{sec:ntype}

\subsection{Curves of \texorpdfstring{$n$}{n}-type and a growth criterion}
\label{sec:regular}\label{sec:growth-criterion}

For any divisor $C$ on a surface $X$, Riemann--Roch gives
\begin{equation}\label{eq:rr-general}
 h^1(C)=h^0(C)+h^2(C)-\chi(\OO_X)
 +\frac{K_X\cdot C-C^2}{2}.
\end{equation}
If $C$ is effective, then $h^2(C)\leq p_g(X)$ by Serre duality.
Hence $h^1(C)\leq h^0(C)+q(X)-1$ whenever $C^2\geq K_X\cdot C$.
It therefore suffices to consider curves with $C^2<K_X\cdot C$.
If $\NE(X)$ is rational polyhedral, the numerical classes of
these curves, with finitely many exceptions, lie on finitely
many translates of isotropic nef rays. We follow the argument
of \cite[Proof of Theorem~1.6(b)]{Li26b}.

\begin{lemma}\label{lem:reduction}
Suppose that $\NE(X)$ is rational polyhedral. For each extremal
ray of $\Nef(X)$, choose a Cartier divisor $D_i$ whose numerical
class spans it. Apart from finitely many numerical classes,
every curve $C$ with $C^2<K_X\cdot C$ belongs to a linear system
\[
 |B+nD_i+P|,\qquad D_i^2=0,\quad n\geq1,\quad P\in T,
\]
where $B$ belongs to a fixed finite set of nef divisors.
\end{lemma}

\begin{proof}
Since distinct negative curves span distinct extremal rays
of $\NE(X)$, there are only finitely many negative curves.
Thus we may assume that $C$ is nef. After renumbering the
$D_i$, we may write
\[
 C\equiv\sum_{i=1}^s a_iD_i,\qquad
 a_1\geq a_2\geq\cdots\geq a_s\geq0.
\]
By the Hodge index theorem, $D_i\cdot D_j\geq1$ for $i\ne j$.
Put $M=\sum_i\max\{K_X\cdot D_i,0\}$. Then
\[
 a_1^2D_1^2+2a_1\sum_{i=2}^s a_i
 \leq C^2<K_X\cdot C\leq Ma_1.
\]
Thus $\sum_{i=2}^s a_i<M/2$. If $D_1^2>0$ or $a_1<1$,
all coefficients are bounded, so only finitely many numerical
classes occur. Otherwise, put $n=\lfloor a_1\rfloor\geq1$.
The classes of $C-nD_1$ are nef lattice points in a bounded
set. Since the group $\Pic^\tau(X)$ of numerically trivial
line bundles has finite quotient by $T$, each $C-nD_1$ is
algebraically equivalent to one of finitely many nef divisors $B$.
\end{proof}

For nef divisors $D,B$ with $D^2=0$, put
$\alpha=\tfrac12 K_X\cdot D-B\cdot D$. For any curve
$C\in|B+nD+P|$ with $P\in T$, \eqref{eq:rr-general} gives
\begin{equation}\label{eq:ntype-rr}
 h^1(C)=h^0(C)+h^2(C)+n\alpha-\chi(B).
\end{equation}
Thus we need a linear lower bound for $h^0(C)$ only when
$\alpha>0$. If $\kappa(D)>0$, multiplication of sections and
Theorem~\ref{thm:growth} give such a bound uniformly in $P$
(see \eqref{eq:linear-growth} below).

On odd fake quadrics, the classes of the curves of \emph{$n$-type}
introduced in~\cite[Definition~1.7]{Li26c} lie on a translate
of an isotropic ray. In view of Lemma~\ref{lem:reduction} and
the growth criteria in~\cite{Li26a,Li26b}, we extend this notion
to arbitrary surfaces in the remaining case $\alpha>0$ and
$\kappa(D)\leq0$.

\begin{definition}\label{def:ntype}
A pair $(D,B)$ of nef divisors is \emph{admissible} if
\[
 D^2=0,\qquad \kappa(D)\leq0,\qquad K_X\cdot D>2B\cdot D.
\]
For an admissible pair $(D,B)$ and an integer $n\geq1$,
a curve algebraically equivalent to $B+nD$ is called a
\emph{curve of $n$-type} associated with $(D,B)$. Put
\[
 T_n(D,B)=\{P\in T:|B+nD+P|\text{ contains a curve}\},
 \quad
 I_{D,B}=\{n\geq1:T_n(D,B)\ne\varnothing\}.
\]
For $n\in I_{D,B}$, set
\[
 \mu_{D,B}(n)=\min_{P\in T_n(D,B)}h^0(B+nD+P).
\]
\end{definition}

When $q(X)=0$, algebraic and linear equivalence coincide,
so $\mu_{D,B}(n)=h^0(B+nD)$ for every $n\in I_{D,B}$.
When $q(X)>0$, it is essential to allow the twist $P$ to vary
with $n$. Indeed, $I_{D,B}$ may be infinite even though,
for each fixed $P\in T$, the system $|B+nD+P|$ contains a
curve for only finitely many $n$
(see Proposition~\ref{prop:fixed-pair-finite}).

\begin{theorem}\label{thm:ntype}
Let $X$ be a surface. Consider the following statements.
\begin{enumerate}
\item $X$ satisfies the BCP.
\item For every admissible pair $(D,B)$ with $I_{D,B}$ infinite,
we have
\[
 \liminf_{\substack{n\to\infty\\ n\in I_{D,B}}}
 \frac{\mu_{D,B}(n)}{n}>0.
\]
\end{enumerate}
Then \textup{(1)} implies \textup{(2)} with a positive lower
bound depending only on $X$. The converse holds if $\NE(X)$
is rational polyhedral.
\end{theorem}

\begin{proof}
Suppose that $X$ satisfies the BCP with constant $c_X>1$ and
let $(D,B)$ be an admissible pair with $I_{D,B}$ infinite.
Since $D^2=0$, Riemann--Roch gives
$\alpha=\chi(B)-\chi(B+D)\in\bZ_{>0}$.
For $n\in I_{D,B}$, choose a curve $C$ of $n$-type associated
with $(D,B)$ such that $h^0(C)=\mu_{D,B}(n)$.
By \eqref{eq:ntype-rr}, we have
\[
 (c_X-1)\mu_{D,B}(n)\geq h^1(C)-h^0(C)
 \geq n\alpha-\chi(B)\geq n-\chi(B).
\]
Hence the limit inferior in \textup{(2)} is at least $1/(c_X-1)$.

Conversely, assume \textup{(2)} and suppose that $\NE(X)$ is
rational polyhedral. In Lemma~\ref{lem:reduction}, choose $D_i$
to be effective with $h^0(D_i)\geq2$ whenever the corresponding
ray contains a divisor of positive Iitaka dimension.
By \eqref{eq:rr-general} and $h^2(C)\leq p_g(X)$, the ratio
$h^1(C)/h^0(C)$ is bounded whenever $K_X\cdot C-C^2$ is bounded
above. Thus it suffices to treat the finitely many pairs $(D,B)$
in Lemma~\ref{lem:reduction}. Fix such a pair. For a curve
$C\in|B+nD+P|$ with $P\in T$, \eqref{eq:ntype-rr} gives
\[
 h^1(C)\leq h^0(C)+p_g(X)+n\alpha-\chi(B).
\]
Since $h^0(C)\geq1$, we may assume that $\alpha>0$.
It remains to show that $h^0(C)\geq c_{D,B}n$ for $n\gg0$,
where $c_{D,B}>0$ is independent of $P$.
If $\kappa(D)>0$, then $D$ is effective and $h^0(D)\geq2$
by construction. Hence
\begin{equation}\label{eq:linear-growth}
 n+1\leq h^0(nD)\leq h^0(C+nD)\leq 2h^0(C)+3M.
\end{equation}
The first inequality follows by taking monomials in two
independent sections of $\OO_X(D)$. The last follows by applying
Theorem~\ref{thm:growth}\textup{(1)} at $n$ and $2n$ with the
same twist $P$. Since $M$ depends only on $B$ and $D$, this
gives the required bound. If $\kappa(D)\leq0$, then $(D,B)$ is
admissible. We need only consider the case where $I_{D,B}$ is
infinite. Now \textup{(2)} gives
$h^0(C)\geq\mu_{D,B}(n)\geq c_{D,B}n$ for $n\gg0$.
\end{proof}

We now extend~\cite[Theorem~1.6(a)]{Li26b} to surfaces of
arbitrary irregularity.

\begin{corollary}\label{cor:movable}
Suppose that $\NE(X)$ is rational polyhedral and that every
extremal ray of $\Nef(X)$ is spanned by a divisor $D$ satisfying
\[
 K_X\cdot D\leq0\quad\text{or}\quad\kappa(D)>0.
\]
Then $X$ satisfies the BCP.
\end{corollary}

\begin{proof}
By hypothesis, we may choose the $D_i$ in Lemma~\ref{lem:reduction}
to be effective with $h^0(D_i)\geq2$ whenever $K_X\cdot D_i>0$.
For each pair $(D_i,B)$ with $\alpha>0$, we have
$K_X\cdot D_i>2B\cdot D_i\geq0$. Thus \eqref{eq:linear-growth}
gives $n\leq(2+3M)h^0(C)$ for every curve $C\in|B+nD_i+P|$
with $P\in T$. The assertion follows from \eqref{eq:ntype-rr}
and Lemma~\ref{lem:reduction}.
\end{proof}

\begin{example}\label{ex:one-reducible}
Let $\pi:X\to B$ be a relatively minimal Jacobian elliptic
surface with finite Mordell--Weil group and exactly one
reducible fiber. Suppose that $\chi(\OO_X)\geq\rho(X)$ and
let $F$ be a general fiber. By~\cite[Theorem~1.10(1)]{Li26b},
$\NE(X)$ is simplicial. The intersection calculations in the
proof are independent of $q(X)$ and show that every extremal
ray of $\Nef(X)$ other than $\bR_{\geq0}[F]$ is spanned by
a big divisor. Since $K_X\cdot F=0$, Corollary~\ref{cor:movable}
implies that $X$ satisfies the BCP. This removes the assumption
$q(X)=0$ from~\cite[Theorem~1.10(2)]{Li26b}.
\end{example}

\begin{proof}[Proof of Theorem~\ref{thm:main}]
Let $(D,B)$ be an admissible pair with $I_{D,B}$ infinite.
Since finitely many curves generate $\NE(X)$, a positive
multiple of $D$ is numerically equivalent to an effective
divisor. As $q(X)=0$, the group $\Pic^\tau(X)$ is finite.
Thus $mD\sim A$ for some $m>0$ and some nonzero effective
divisor $A$.

Fix $0\leq i<m$ such that $i+km\in I_{D,B}$ for infinitely
many $k$ and put $B_i=B+iD$. The sequence $h^0(B_i+kA)$
is nondecreasing. If it were bounded, it would eventually be
constant, so
\[
 |B_i+kA|=|B_i+(k-2)A|+2A\qquad(k\gg0).
\]
Every member would then contain $2A$, contrary to the choice
of $i$. Hence Theorem~\ref{thm:growth}\textup{(1)} gives
$h^0(B_i+kA)=c_i k+O(1)$ with $c_i>0$. Since $\Pic^0(X)=0$
and there are only finitely many residue classes, the assertion
follows from Theorem~\ref{thm:ntype}.
\end{proof}

\begin{corollary}\label{cor:rational}
Let $X$ be a surface with rational polyhedral closed Mori cone.
If $q(X)=0$ and $\rho(X)\geq3$, then $X$ satisfies the BCP.
In particular, every rational surface with rational polyhedral
closed Mori cone satisfies the BCP.
\end{corollary}

\begin{proof}
For $\rho(X)\geq3$, apply \cite[Proposition~2.3(2)]{CLTU} and
Theorem~\ref{thm:main}. A rational surface has $q(X)=0$ and, if
$\rho(X)\leq2$, is either $\bP^2$ or a Hirzebruch surface. In
both cases its cone is generated by curves.
\end{proof}

\begin{example}\label{ex:gm}
Let $X$ be the rational surface associated with a plane divisorial
valuation that is non-positive at infinity. Galindo and
Monserrat~\cite[Theorem~1]{GM16} proved that the strict transforms
of the line at infinity and of the exceptional divisors generate
$\NE(X)$. Hence $X$ satisfies the BCP by Corollary~\ref{cor:rational}.
\end{example}

\begin{example}\label{ex:elliptic}
Let $\pi:X\to\bP^1$ be a relatively minimal semistable Jacobian
elliptic surface with finite Mordell--Weil group and
$\chi=\chi(\OO_X)\geq3$. Suppose that the reducible fibers are of
types $I_{n_1},\ldots,I_{n_s}$, where $s\geq1$, and that
\[
 \delta(\pi):=\sum_{i=1}^s
 \frac{\lfloor n_i^2/4\rfloor}{n_i}\leq\chi.
\]
Then $q(X)=0$. By \cite[Theorem~1.1(1), v2]{LLL26}, the zero section
and the components of the reducible fibers generate $\NE(X)$.
Thus $X$ satisfies the BCP by Theorem~\ref{thm:main}.
In particular, this settles the boundary case $\delta(\pi)=\chi\geq4$
in \cite[Problem~1.9(2)]{LL26}, without any assumption on the
Iitaka dimension of the isotropic nef divisor in that problem.
\end{example}

\subsection{The distribution of cohomology pairs}
\label{sec:consequences}

Let $X$ be as in Theorem~\ref{thm:lines-intro}. We show that
$h^1(L)$ is bounded for nef divisors $L$ whose classes lie
outside finitely many translates of isotropic nef rays. This
gives finitely many horizontal lines. Along each translate,
the error in Theorem~\ref{thm:growth}\textup{(1)} takes values
in a bounded subset of $\tfrac1r\bZ$. Riemann--Roch then gives
the remaining lines.

\begin{theorem}\label{thm:lines}
Suppose that $\NE(X)$ is generated by finitely many curves.
Then the set
\[
 \{(h^0(L),h^1(L)): L\text{ is a nef Cartier divisor on }X\}
\]
is contained in a finite union of affine lines defined over $\bQ$.
\end{theorem}

\begin{proof}
Choose generators $D_1,\ldots,D_s$ of the extremal rays of
$\Nef(X)$ as in Lemma~\ref{lem:reduction}.
Each isotropic $D_i$ is numerically equivalent to a nonnegative
rational combination of the curves generating $\NE(X)$.
Clearing denominators, we may thus choose all such $D_i$ to be
effective. Fix an ample divisor $H$ and let $A$ run through
the divisors $D_i$ with $D_i^2>0$ and the sums $D_i+D_j$
with $i<j$. By the Hodge index theorem, each such $A$ is big
and nef. Hence we may choose $m\gg0$ with
$mD_i\cdot H>K_X\cdot H$ for all $i$ and fix a divisor
$E_A\in|mA-K_X-H|$ for each $A$.

Let $L$ be a nef Cartier divisor on $X$. Suppose first that
$L-mA$ is nef for some $A$. Since $L-E_A\sim K_X+H+(L-mA)$,
Kodaira vanishing gives $h^1(L)=h^1(E_A,\OO_{E_A}(L))$.
For $0<E\leq E_A$, write $E=E'+\Gamma$ with $E'\geq0$ and
$\Gamma$ a curve. We have an exact sequence
\[
 0\longrightarrow\OO_\Gamma(L-E')
 \longrightarrow\OO_E(L)
 \longrightarrow\OO_{E'}(L)\longrightarrow0.
\]
Since $(L-E')\cdot\Gamma\geq-E'\cdot\Gamma$, Serre duality
on $\Gamma$ gives a bound for $h^1(\Gamma,\OO_\Gamma(L-E'))$
independent of $L$. By induction on the number of components
of $E$ counted with multiplicities, the same holds for
$h^1(E,\OO_E(L))$. As there are only finitely many $E_A$,
$h^1(L)$ takes only finitely many values. Thus the corresponding
pairs lie on finitely many horizontal lines.

Suppose now that none of the divisors $L-mA$ is nef.
After renumbering the $D_i$, we may write
\[
 L\equiv\sum_{i=1}^s a_iD_i,\qquad
 a_1\geq a_2\geq\cdots\geq a_s\geq0.
\]
If $a_1<m$, only finitely many numerical classes occur, each
giving finitely many pairs by semicontinuity and the finiteness
of $\Pic^\tau(X)/T$. Thus we may assume that $a_1\geq m$.
By the choice of the divisors $A$, we have $D_1^2=0$ and
$a_i<m$ for all $i\geq2$. Moreover,
$L\cdot H\geq mD_1\cdot H>K_X\cdot H$, so $h^2(L)=0$.
Put $D=D_1$ and $n=\lfloor a_1\rfloor$. The classes of $L-nD$
are nef lattice points in a bounded set. As in the proof of
Lemma~\ref{lem:reduction}, we obtain
\[
 L\sim B+nD+P,\qquad P\in T,
\]
with only finitely many choices of $(D,B)$. Fix such a pair
and put $\alpha=\tfrac12 K_X\cdot D-B\cdot D$.
By Theorem~\ref{thm:growth}\textup{(1)}, the integer
$k=rh^0(L)-nd(P)$ satisfies $|k|\leq rM$.
Thus both $k$ and $d(P)$ take only finitely many values.
By Riemann--Roch,
\[
 (h^0(L),h^1(L))
 =\left(\frac{k}{r},\frac{k}{r}-\chi(B)\right)
 +\frac{n}{r}\bigl(d(P),d(P)+r\alpha\bigr).
\]
For each choice of $k$ and $d(P)$, the pairs lie on the
vertical line $x=k/r$ if $d(P)=0$ and on a line of slope
$1+r\alpha/d(P)$ otherwise.
\end{proof}

\begin{proof}[Proof of Theorem~\ref{thm:lines-intro}]
Every curve of nonnegative self-intersection is nef.
Since $X$ has only finitely many negative curves, the assertion
follows from Theorem~\ref{thm:lines}.
\end{proof}

For a curve $C$, put $(x,y)=(h^0(C),h^1(C))$. The slope of
the line joining the origin to $(x,y)$ is $h^1(C)/h^0(C)$.
On a nonvertical line $y=ax+b$, this ratio is $a+b/x$, which
is bounded for $x\geq1$ and tends to $a$ as $x\to\infty$.
On a vertical line $x=h$, the ratios lie in $\tfrac1h\bZ$.
They have no finite accumulation point and are unbounded
if the line contains infinitely many distinct pairs.

\begin{corollary}\label{prop:fixed-h0}
Suppose that $\NE(X)$ is generated by finitely many curves.
Then $X$ satisfies the BCP if and only if, for each integer
$h\geq1$, $h^1(C)$ is bounded as $C$ runs through the curves
on $X$ with $h^0(C)=h$.
More precisely, if $X$ fails the BCP, there exist an admissible
pair $(D,B)$ with $D$ effective, an integer $h\geq1$ and curves
\[
 C_j\in|B+n_jD+P_j|,\qquad h^0(C_j)=h,\qquad h^1(C_j)\to\infty,
\]
where the $n_j$ are strictly increasing and the $P_j\in T$
are pairwise distinct.
\end{corollary}

\begin{proof}
By Theorem~\ref{thm:lines-intro} and the preceding observation,
the BCP fails if and only if some vertical line $x=h$ contains
infinitely many distinct pairs. In this case, choose curves
$C_j$ with $h^0(C_j)=h$ and $h^1(C_j)\to\infty$.
Since $h^2(C_j)\leq p_g(X)$, \eqref{eq:rr-general} gives
$K_X\cdot C_j-C_j^2\to\infty$. Applying Lemma~\ref{lem:reduction}
with the generators chosen in the proof of Theorem~\ref{thm:lines},
we obtain a subsequence, still denoted by $C_j$, such that
$C_j\in|B+n_jD+P_j|$ with $B,D$ fixed and $n_j$ strictly
increasing. For any ample divisor $H$, $(K_X-C_j)\cdot H<0$
for $j\gg0$. Thus $h^2(C_j)=0$ and \eqref{eq:ntype-rr} gives
\begin{equation}\label{eq:failure}
 h^1(C_j)=h+n_j\alpha-\chi(B),\qquad
 \alpha=\tfrac12 K_X\cdot D-B\cdot D>0.
\end{equation}
By Theorem~\ref{thm:growth}\textup{(1)}, $n_jd(P_j)\leq r(h+M)$.
Thus $d(P_j)=0$ for $j\gg0$, whence
\[
 h^0(kD)\leq h^0(C_j+kD)=H_{n_j+k}(P_j)\leq M
 \qquad(k\geq0).
\]
Since $D$ is effective, $\kappa(D)=0$. Thus $(D,B)$ is admissible.
If $P_i=P_j$ for some $i<j$, then
$|C_i|+(n_j-n_i)D\subseteq|C_j|$. Both linear systems have
dimension $h-1$, so equality holds, contradicting the
integrality of $C_j$.
\end{proof}

\begin{corollary}\label{prop:ratios}
Suppose that $\NE(X)$ is generated by finitely many curves.
The finite accumulation points of
\[
 \left\{\frac{h^1(C)}{h^0(C)}: C\subset X\text{ a curve}\right\}
\]
form a finite subset of $\bQ$. More precisely, they are the
slopes of the nonvertical lines that do not pass through the
origin and contain infinitely many distinct pairs $(h^0(C),h^1(C))$.
\end{corollary}

\begin{proof}
By Theorem~\ref{thm:lines-intro}, it suffices to consider the
finitely many nonvertical lines $y=ax+b$ containing infinitely
many distinct pairs. If $b=0$, the ratio is constant. Otherwise,
distinct pairs give distinct ratios $a+b/x$. Since $x$ ranges
over an infinite set of positive integers, the only accumulation
point of these ratios is $a$.
\end{proof}

\begin{remark}\label{rem:zero-slope}
Let $X$ be as in Theorem~\ref{thm:lines} and choose the $D_i$
as in its proof. For each of the finitely many admissible pairs
$(D,B)$ arising in Lemma~\ref{lem:reduction}, the open subset
\[
 U_{D,B}:=\{P\in T:d(P)=0\}=\{P\in T:c_K(P)<K\}
\]
is determined by the thickening $KrD$
(see \eqref{eq:zerolocus} and Theorem~\ref{thm:growth}\textup{(3)}).
If $P\in U_{D,B}$ and $C\in|B+nD+P|$ is a curve, then
$h^0(C)\leq M$ and $h^1(C)\geq n\alpha-\chi(B)$ with $\alpha>0$.
This and the proof of Corollary~\ref{prop:fixed-h0} show that
$X$ satisfies the BCP if and only if, for each such pair,
\[
 T_n(D,B)\cap U_{D,B}=\varnothing\qquad(n\gg0).
\]
For fixed $P\in U_{D,B}$, the sequence $H_n(P)$ stabilizes,
so eventually every member of $|B+nD+P|$ contains $2D$.
The issue is whether curves can be excluded uniformly in $P$.
\end{remark}

\section{Ruled surfaces and their double covers}
\label{sec:ruled-covers}

\subsection{Decomposable ruled surfaces}\label{sec:ruled}
Let $\pi\colon X=\bP_Y(\OO_Y\oplus L)\to Y$ be as in
Theorem~\ref{thm:ruled}. Let $F$ be a fiber and let $S,S'$
be the sections defined by the quotients onto $L$ and $\OO_Y$,
respectively. Then $\OO_X(S)\simeq\OO_X(1)$ and
\[
 S^2=F^2=0,\qquad S\cdot F=1,\qquad
 K_X\equiv-2S+(2g-2)F.
\]
Moreover, $q(X)=g$ and $\rho(X)=2$. Since $S$ and $F$ are
nef, their classes generate both $\NE(X)$ and $\Nef(X)$.
For a curve $C$ on $X$, write
$\OO_X(C)\simeq\OO_X(aS)\otimes\pi^*M$, where
$a=C\cdot F\geq0$ and $b=\deg M=C\cdot S\geq0$.
By the projective bundle formula and Riemann--Roch on $Y$,
we have
\begin{align}
 h^i(C)&=\sum_{j=0}^a h^i(Y,M\otimes L^j)\qquad(i=0,1),
 \label{eq:ruled-h0h1}\\
 h^1(C)&=h^0(C)+(g-1-b)(a+1).
 \label{eq:ruled-RR}
\end{align}
Here $L^j$ denotes the $j$-th tensor power of $L$. Thus for
fixed $b<g-1$, the difference $h^1(C)-h^0(C)$ grows linearly
with $a$.

Put $J=\Pic^0(Y)$ and let $W_b\subseteq\Pic^b(Y)$ be the locus
of effective line bundles. We use additive notation on $\Pic(Y)$.
In local fiber coordinates $[u:v]$, the curve $C$ is defined by
$\sum_{j=0}^a s_ju^{a-j}v^j=0$, where $s_j\in H^0(Y,M+jL)$.
If $a\geq2$, both $s_0$ and $s_a$ are nonzero, since otherwise
$C$ would contain $S$ or $S'$ as a component. Thus
\begin{equation}\label{eq:endpoints}
 M,\ M+aL\in W_b,\qquad aL\in W_b-W_b.
\end{equation}
To construct such curves, suppose that $a,b>0$ and that
$M$ and $M+aL$ admit nonzero sections $s$ and $t$,
respectively, with reduced and disjoint zero divisors.
The member of $|aS+\pi^*M|$ defined locally by $su^a+tv^a=0$
is smooth. Indeed, over a zero of $s$ or $t$ the derivative
along the base is nonzero, and elsewhere the derivative along
the fiber is nonzero. Since $a,b>0$, this divisor is ample by
Kleiman's criterion and hence connected.

For the resulting smooth ample curve $C$ to satisfy $h^0(C)=2$,
the pencil spanned by $su^a$ and $tv^a$ must be complete.
By \eqref{eq:ruled-h0h1}, this amounts to choosing $M$ so that
the two extreme summands contribute one section each and all
intermediate summands vanish. For $a\geq2$, this requires $b<g$
by Riemann--Roch. If $\langle L\rangle$ is Zariski dense in $J$
and such curves exist for all $a\gg0$, then
\eqref{eq:endpoints} gives $W_b-W_b=J$, whence $2b\geq g$.
We include the case $g=2$, $b=1$ for use in Section~\ref{sec:covers}.
\begin{lemma}\label{lem:pencils}
Let $L\in J$ be nontorsion. Suppose that $g=2$ or that
$\langle L\rangle$ is Zariski dense in $J$. For each integer
$b$ with $\lceil g/2\rceil\leq b\leq g-1$ and every $n\gg0$,
there exists a smooth ample curve $D_n\equiv nS+bF$ with
$h^0(D_n)=2$.
\end{lemma}

\begin{proof}
Put $W=W_b$. We seek an arithmetic progression
$M,M+L,\ldots,M+nL$ meeting $W$ only at its endpoints.

\smallskip
\noindent
\textbf{Step 1. The two extreme summands.}\quad
Fix a base point on $Y$ and regard $Y$ and $W$ as subvarieties
of $J$ via the Abel maps. Write $[s]$ for multiplication by $s$
on $J$. For any proper irreducible closed subset $Z$ of $J$
and any nonzero integer $s$, we have
$\dim(Z+[s]Y)=\dim Z+1$. Otherwise all translates $Z+sy$,
$y\in Y$, would coincide, forcing $Z=J$ since $[s](Y-Y)$
generates $J$. As $W$ is the sum of $b$ copies of $Y$ and
$b<g\leq2b$, it follows that
\[
 \dim W=b,\qquad [s]W+[t]W=J\quad(st\ne0).
\]

Let $U\subseteq W^2$ be the locus of pairs $(M,N)$ with
unique effective representatives which are reduced and disjoint.
Since $\dim W=b$, the general fiber of the Abel map
$\beta\colon Y^{(b)}\to W$ is a zero-dimensional complete
linear system. Thus $U$ is dense and open by semicontinuity
and the properness of $\beta\times\beta$.
Since $W-W=J$, the difference map
$\delta\colon W^2\to J$, $(M,N)\mapsto N-M$, is surjective.
By Chevalley's theorem, $\delta(U)$ contains a nonempty
open subset $V$ of $J$. If $\langle L\rangle$ is Zariski
dense in $J$, then $nL\in V$ for $n\gg0$ by
Lemma~\ref{lem:uniform-orbit} applied to $J\setminus V$.
If $g=2$, then $b=1$, $W=Y$ and $U=Y^2\setminus\Delta_Y$.
Thus $\delta(U)=J\setminus\{0\}$ contains $nL$ for every
$n\geq1$ since $L$ is nontorsion. In either case, the fiber
dimension theorem gives
\[
 \dim(U\cap\delta^{-1}(nL))\geq e:=2b-g\qquad(n\gg0).
\]

\smallskip
\noindent
\textbf{Step 2. The intermediate summands.}\quad
To exclude intermediate terms, we record the differences
between three points of $W$ by the projective morphism
\[
 f\colon W^3\longrightarrow J^2,\qquad
 (M,N,R)\longmapsto(N-M,R-M).
\]
Projection onto the first two factors identifies $f^{-1}(nL,jL)$
with the locus of pairs $(M,N)\in\delta^{-1}(nL)$ for which
$M+jL\in W$. By upper semicontinuity of fiber dimension,
\[
 \mathcal B=\{(u,v)\in J^2:\dim f^{-1}(u,v)\geq e\}
\]
is closed, where $\dim\varnothing=-1$. It suffices to show
that $(nL,jL)\notin\mathcal B$ for $n\gg0$ and all $0<j<n$.
Indeed, for fixed $n$ the union of these loci would then have
dimension less than $e$ and hence could not contain
$U\cap\delta^{-1}(nL)$ by Step~1. A pair outside this union
gives a smooth ample curve $D_n\in|nS+\pi^*M|$ by the preceding
construction, with $h^0(D_n)=2$ by \eqref{eq:ruled-h0h1}.

By the Mordell--Lang theorem (see, e.g.,~\cite[Theorem~1.1]{GGK26}),
applied to each irreducible component of $\mathcal B$ and the
subgroup $\langle L\rangle^2\subseteq J^2$, the pairs $(n,j)\in\bZ^2$
with $(nL,jL)\in\mathcal B$ form a finite union of cosets of
subgroups of $\bZ^2$. Suppose that such pairs occur for
arbitrarily large $n$ with $0<j<n$. One coset then contains
two such pairs with distinct first coordinates and hence a
progression $(n_0,j_0)+\bZ(a,c)$ with $0<j_0<n_0$ and $a>0$.
Let $A$ be the identity component of the Zariski closure
of $\langle L\rangle$. Since $\mathcal B$ is closed,
$(n_0L+az,j_0L+cz)\in\mathcal B$ for every $z\in A$.
Let $\Gamma\subseteq W\times A$ be the closed locus defined by
\begin{equation}\label{eq:badprogression}
 N:=M+n_0L+az\in W,\qquad R:=M+j_0L+cz\in W.
\end{equation}
The fiber of $\Gamma\to A$ over $z$ is isomorphic to
$f^{-1}(n_0L+az,j_0L+cz)$ and hence has dimension at least
$e$. Thus $\Gamma$ dominates $A$ and $\dim\Gamma\geq\dim A+e$.

\smallskip
\noindent
\textbf{Step 3. Excluding the progression.}\quad
We show that $M$ and $N$ both range over $W$ and that
$c=0$ or $c=a$. Suppose first that $A=J$. By Step~2,
$\dim\Gamma\geq g+e=2b$. The morphism
$\Gamma\to W^2$, $(M,z)\mapsto(M,N)$, has finite fibers
since $az=N-M-n_0L$. Its image is closed by properness
and has dimension $2b$, hence equals $W^2$.
Eliminating $z$ from \eqref{eq:badprogression}, we obtain
\[
 aR=(a-c)M+cN+(aj_0-cn_0)L.
\]
If $c\notin\{0,a\}$, then Step~1 gives
\[
 J=[a-c]W+[c]W+(aj_0-cn_0)L\subseteq[a]W,
\]
contradicting $\dim[a]W=b<g$. Thus $c=0$ or $c=a$.

Suppose now that $A\ne J$. By assumption, $g=2$ and hence
$b=1$ and $W=Y$. Since $L$ is nontorsion, $A$ is an elliptic
curve. For each $M\in Y$, the intersection $Y\cap(M+n_0L+A)$
is finite since $Y$ contains no translate of $A$.
As multiplication by $a$ on $A$ is finite, the projection
$\Gamma\to Y$ has finite fibers. Let $C$ be the normalization
of an irreducible component of $\Gamma$ dominating $A$.
Since the projection $\Gamma\to Y$ has finite fibers, $C$ is a
curve and both projections $M\colon C\to Y$ and $z\colon C\to A$
are surjective. Let $h\colon Y\to J/A$ be the finite morphism
induced by the quotient. The maps $h\circ M,h\circ N,h\circ R$
differ by translations. Dividing their common positive degree by
$\deg h$, we obtain $\deg M=\deg N=\deg R$.
For a symmetric ample divisor $H$ on $J$, put
$\ell_k=\deg_C(M+kz)^*H$ for $k\in\bZ$.
The parallelogram identity gives
\[
 \ell_{k+1}-2\ell_k+\ell_{k-1}=2\deg_C z^*H>0.
\]
Thus $\ell_k$ is quadratic in $k$. Since translations preserve
the numerical class of $H$, we have
$\ell_0=\ell_a=\ell_c=(H\cdot Y)\deg M$.
Hence again $c=0$ or $c=a$.

In either case, \eqref{eq:badprogression} gives
$R=M+j_0L$ or $R=N+(j_0-n_0)L$. Since both $M$ and $N$
range over $W$, we have $W+kL\subseteq W$ for $k=j_0$ or
$j_0-n_0$, hence equality by irreducibility.
As $k\ne0$, the Zariski closure of $\langle kL\rangle$
contains $A$. Thus $W$ contains a translate of $A$,
a contradiction.
\end{proof}

\begin{proof}[Proof of Theorem~\ref{thm:ruled}]
The assertions on $\rho(X)$, $q(X)$ and $\NE(X)$ follow from
the description of $X$ above. By \eqref{eq:ruled-RR}, to prove
the BCP it suffices to bound $(a+1)/h^0(C)$ for curves with
$0\leq b\leq g-2$.

\textup{(1)} Suppose first that $L$ has order $r$.
The summands in the expression for $h^0(C)$ in
\eqref{eq:ruled-h0h1} are periodic with period $r$ and
at least one is nonzero. Hence
\[
 h^0(C)\geq\max\{1,\lfloor(a+1)/r\rfloor\}
 \geq\frac{a+1}{2r}.
\]
Suppose now that $g\leq2$ and $L$ is nontorsion.
It remains to consider $g=2$ and $b=0$. Since
$W_0-W_0=\{0\}$, \eqref{eq:endpoints} excludes $a\geq2$.
Thus the BCP holds in either case.

\textup{(3)} Suppose that $g\geq4$ and $\langle L\rangle$
is Zariski dense in $J$. Fix an integer $b$ with
$\lceil g/2\rceil\leq b\leq g-2$. By Lemma~\ref{lem:pencils},
for every $n\gg0$ there exists a smooth ample curve
$C_n\equiv nS+bF$ with $h^0(C_n)=2$. By \eqref{eq:ruled-RR},
\[
 h^1(C_n)=2+(g-1-b)(n+1).
\]

\textup{(2)} Suppose that $J$ is simple. By \textup{(1)},
we may assume that $g\geq3$ and $L$ is nontorsion.
Then $\langle L\rangle$ is Zariski dense in $J$.
If $g=3$, we need only consider $b=0,1$. In both cases
$\dim(W_b-W_b)\leq2b<g$. By \eqref{eq:endpoints} and
Lemma~\ref{lem:uniform-orbit}, only finitely many values
of $a$ occur. This proves the BCP.
If $g\geq4$, taking $b=g-2$ in \textup{(3)}
gives smooth ample curves $C_n$ with
\[
 h^0(C_n)=2,\qquad h^1(C_n)=n+3.
\]
Hence $X$ fails the BCP.
\end{proof}

\begin{remark}\label{rem:exceptional-index}
The last exceptional index in Theorem~\ref{thm:growth}\textup{(2)}
may be arbitrarily large as $P$ varies. Indeed, suppose that
$g\geq1$ and $\langle L\rangle$ is Zariski dense in $J$.
Taking $D=S$, we have $r=1$ since $\OO_S(S)\simeq L$.
For $B=0$ and $P_N=\pi^*L^{-N}$ with $N\geq1$,
\eqref{eq:ruled-h0h1} gives
\[
 H_n(P_N)=\sum_{j=0}^n h^0(Y,L^{j-N})
 =\begin{cases}
 0 & \text{if } n<N,\\
 1 & \text{if } n\geq N.
 \end{cases}
\]
Thus $d(P_N)=0$ and the only exceptional index is $N-1$.
\end{remark}

\begin{remark}
Equation~(5) in the proof of \cite[Lemma~2.9]{Li26a} replaces
the sum in \eqref{eq:ruled-h0h1} by $(a+1)h^i(Y,M)$.
Although the line bundles $M+jL$ have the same degree,
their cohomology may vary. Indeed, let $C_n\in|nS+\pi^*M_n|$
be the curves in Theorem~\ref{thm:ruled}\textup{(3)}.
Since $h^0(C_n)=2$, it follows from \eqref{eq:ruled-h0h1}
and \eqref{eq:endpoints} that
$h^0(Y,M_n)=h^0(Y,M_n+nL)=1$.
Thus the proposed formula would give $h^0(C_n)=n+1$.
Moreover, since $h^1(C_n)\to\infty$, these curves give
counterexamples to \cite[Theorem~1.5(2)]{Li26a}.
For torsion $L$, the assertion holds by
Theorem~\ref{thm:ruled}\textup{(1)}.
\end{remark}
The curves $C_n$ in Theorem~\ref{thm:ruled}\textup{(3)} give
infinitely many distinct cohomology pairs on the vertical line
$x=2$ in Theorem~\ref{thm:lines-intro}. Since $h^0(mS)=1$
for all $m\geq1$ and $\alpha=g-1-b>0$, the pair $(S,bF)$ is
admissible. Writing $F=\pi^*y_0$ and $C_n\in|nS+\pi^*M_n|$,
we see that $C_n$ is of $n$-type for $(S,bF)$ with twist
$P_n=\pi^*(M_n-by_0)$. By \eqref{eq:endpoints}, every such
curve has at least two independent sections for $n\geq2$.
Hence $\mu_{S,bF}(n)=2$ for $n\gg0$. Thus $T_n(S,bF)$ is
nonempty for every large $n$, although for simple $J$ each
fixed twist occurs only finitely often.

\begin{proposition}\label{prop:fixed-pair-finite}
In the notation of Theorem~\ref{thm:ruled}, suppose that
$g\geq4$, $\Jac(Y)$ is simple and $L$ is nontorsion.
Then $X$ fails the BCP. Nevertheless, for every admissible
pair $(D,B)$ and every fixed $P\in\Pic^0(X)$, the linear
system $|B+nD+P|$ contains a curve for only finitely many $n$.
\end{proposition}
\begin{proof}
The first assertion follows from
Theorem~\ref{thm:ruled}\textup{(2)}.
Since $D$ is nef, $D^2=0$ and $K_X\cdot D>0$, we have
$D\equiv kS$ for some positive integer $k$. Write
\[
 D\sim kS+\pi^*Q,\qquad B+P\sim aS+\pi^*M,
\]
where $Q\in J$ and $b:=\deg M<g-1$ by the admissibility
of $(D,B)$. If $|B+nD+P|$ contains a curve and $a+nk\geq2$,
then \eqref{eq:endpoints} gives
\[
 M+nQ,\quad M+aL+n(Q+kL)\in W_b.
\]
Since $L$ is nontorsion, at least one of $Q$ and $Q+kL$
is nontorsion and hence generates a Zariski dense subgroup
of $J$ by simplicity. As $W_b$ is a proper closed subset
of $\Pic^b(Y)$, Lemma~\ref{lem:uniform-orbit} shows that
only finitely many such $n$ occur.
\end{proof}

\subsection{Double covers of ruled surfaces}\label{sec:covers}
We use the notation of Theorem~\ref{thm:cover}.
For nontorsion $L$, the curves $D_n$ of Lemma~\ref{lem:pencils}
with $g=2$ and $b=1$ satisfy $h^0(D_n)=h^1(D_n)=2$.
Pullback preserves the pencil while $h^1(f^*D_n)$ grows linearly.

Fix $L\in\Pic^0(Y)$. Both $B\equiv3S+5F$ and $K_X+B\equiv S+7F$
are ample, and $|2B|$ is base point free since the coefficient
bundles $2M+jL$ $(0\leq j\leq6)$ have degree ten.
To apply Corollary~\ref{cor:movable} when $L$ is torsion,
we first determine the Picard number for very general $R$.
\begin{lemma}\label{lem:cover-rank}
For very general $R\in|2B|$, the pullback
$f^*\colon\NS(X)_{\bQ}\to\NS(V)_{\bQ}$ is an isomorphism.
\end{lemma}

\begin{proof}
Let $\iota$ be the covering involution and denote its eigenspaces
by the superscripts $+$ and $-$. Since $f_*f^*=2\id$ and
$f^*f_*=\id+\iota^*$, we have $\NS(V)_{\bQ}^+=f^*\NS(X)_{\bQ}$.
By the Lefschetz $(1,1)$-theorem, it suffices to show that
$H^{1,1}(V)^-$ contains no nonzero rational classes for very
general $R$.

\smallskip
\noindent
\textbf{Step 1. The differential of the period map.}\quad
Put $H=K_X+B$ and let $\mathcal T=T_X(-\log R)$ be the
sheaf of vector fields tangent to $R$. In local coordinates
$x,y$ with $R=(x=0)$, the cover is given by $z^2=x$. Thus
\[
 (f_*T_V)^+\simeq\mathcal T,\qquad
 (f_*\omega_V)^-\simeq\OO_X(H),\qquad
 (f_*\Omega_V^1)^-\simeq\mathcal T(H).
\]
The last isomorphism is induced by contraction. Indeed,
contracting the local generator $dx\wedge dy/z$ of
$(f_*\omega_V)^-$ with the invariant lifts of $x\partial_x$
and $\partial_y$ gives $z\,dy$ and $-2\,dz$, respectively,
which form a local basis of $(f_*\Omega_V^1)^-$.

Let $\delta$ and $\delta_H$ denote the boundary maps of
\begin{equation}\label{eq:cover-log}
 0\longrightarrow\mathcal T\longrightarrow T_X
 \longrightarrow\OO_R(2B)\longrightarrow0
\end{equation}
and its twist by $H$, respectively. For $s\in H^0(X,2B)$,
write the deformed equation in local frames as
\[
 z_i^2=u_i+\epsilon s_i,\qquad \epsilon^2=0.
\]
Choose local vector fields $\xi_i$ such that
$\xi_i(u_i)=s_i+c_i u_i$. Such vector fields exist by the
smoothness of $R$. The changes of coordinates given by
\[
 \id+\epsilon\xi_i,\qquad z_i\mapsto(1+\epsilon c_i/2)z_i
\]
trivialize the deformation locally and commute with the covering
involution. On overlaps, the transition vector fields are the
invariant lifts of $\xi_i-\xi_j\in\mathcal T$. Thus the
Kodaira--Spencer class is represented, up to sign, by
$\delta(s|_R)$.
Contraction with a two-form corresponds to multiplication
by $\omega\in H^0(X,H)$. By naturality,
$\delta(s|_R)\cdot\omega=\delta_H((s\omega)|_R)$.
Thus the differential of the period map induces, up to sign,
the map (cf.~\cite[(3.1)]{Pardini})
\[
 \Phi_R\colon H^0(X,2B)\otimes H^0(X,H)
 \longrightarrow H^{1,1}(V)^-,\qquad
 s\otimes\omega\longmapsto\delta_H((s\omega)|_R).
\]

\smallskip
\noindent
\textbf{Step 2. Surjectivity of $\Phi_R$.}\quad
We prove surjectivity for every smooth $R$.
The outer terms of the cotangent sequence of $\pi$ twisted
by $B$ are $\OO_X(B+\pi^*K_Y)$ and $\OO_X(B-2S+\pi^*L)$.
By the projective bundle formula, their direct images split
into line bundles of degrees seven and five, respectively,
and their higher direct images vanish. Thus
\[
 H^1(X,T_X(H))=H^1(X,\Omega_X^1(B))=0,
\]
so $\delta_H$ is surjective. The restriction map
$H^0(X,2B+H)\to H^0(R,\OO_R(2B+H))$ is also surjective
since $H^1(X,H)=0$ by Kodaira vanishing.

It remains to prove the surjectivity of the multiplication map
\[
 H^0(X,2B)\otimes H^0(X,H)\longrightarrow H^0(X,2B+H).
\]
Each monomial of degree seven in the fiber coordinates is
a product of monomials of degrees six and one. The corresponding
coefficient bundles $U,W$ on $Y$ have degrees ten and seven,
respectively. Since $\deg(U-W)=3>2g(Y)-2$, the base point
free pencil trick applied to $W$ gives the surjectivity of
\[
 H^0(Y,U)\otimes H^0(Y,W)\longrightarrow H^0(Y,U+W).
\]
This proves the claim.

\smallskip
\noindent
\textbf{Step 3. The Hodge loci.}\quad
On an affine chart of $|2B|$, normalize one coefficient of the
branch equation. The scaling direction restricts to zero on $R$,
so the map in Step~2 remains surjective.
Suppose that a flat rational anti-invariant class $\gamma$
remains of type $(1,1)$ on an open set. Its pairing with every
local section of the bundle of holomorphic two-forms vanishes.
Differentiating gives $\langle\gamma,\Phi_R(s\otimes\omega)\rangle=0$
for all $s\in H^0(X,2B)$ and $\omega\in H^0(X,H)$.
By Step~2, $\gamma$ is orthogonal to $H^{1,1}(V)^-$.
In particular, $\gamma^2=0$. Since $\gamma$ is anti-invariant,
we also have $\gamma\cdot f^*B=0$. As $f^*B$ is ample, the
Hodge index theorem gives $\gamma=0$.
By the algebraicity of Hodge loci~\cite{CDK}, the exceptional
locus is therefore contained in a countable union of proper
closed subsets of $|2B|$.
\end{proof}

\begin{proof}[Proof of Theorem~\ref{thm:cover}]
By the double cover formulas,
\[
 K_V=f^*(K_X+B),\qquad
 f_*\OO_V=\OO_X\oplus\OO_X(-B).
\]
Thus $K_V$ is ample and $K_V^2=28$. By Serre duality and
Kodaira vanishing, $q(V)=q(X)=2$. Moreover,
\[
 \chi(\OO_V)=2\chi(\OO_X)+\tfrac12 B\cdot(K_X+B)=11,
\]
whence $p_g(V)=12$.

\textup{(1)} Suppose that $L$ is nontorsion and fix a smooth
$R\in|2B|$. By the proof of Lemma~\ref{lem:pencils} with $b=1$,
for every $n\gg0$ there exist distinct points $p_n,q_n\in Y$
such that
\[
 p_n+nL\sim q_n,\qquad h^0(Y,p_n+jL)=0\quad(0<j<n).
\]
The complete pencil $|nS+\pi^*p_n|$ has its two base points
on $S\cup S'$, one over $p_n$ and the other over $q_n$.

We claim that the pencil has no base point on $R$ for
$n\gg0$. Indeed, the $p_n$ are pairwise distinct, as are
the $q_n$. For $m<n$, the equality $p_m=p_n$ would give
$p_n+mL\sim q_m$, while $q_m=q_n$ would give
$p_n+(n-m)L\sim p_m$, contradicting the above vanishing
in either case. Since $R$ is smooth and ample, it is
irreducible. Thus both $p_n$ and $q_n$ avoid the finite set
$\pi(R\cap(S\cup S'))$ for $n\gg0$.

A general member $D_n$ of the pencil is smooth and ample by
the construction in Lemma~\ref{lem:pencils}. Since the pencil
restricts to a base point free linear system on $R$, Bertini's
theorem shows that $D_n$ meets $R$ transversely. Thus
$C_n=f^*D_n$ is smooth and ample, hence connected.
By the projection formula,
\[
 h^i(C_n)=h^i(D_n)+h^i(D_n-B)\qquad(i=0,1).
\]
By \eqref{eq:ruled-RR}, $h^1(D_n)=h^0(D_n)=2$. Since
$D_n-B\sim(n-3)S+\pi^*(p_n-M)$, the projective bundle
formula gives
\[
 h^i(D_n-B)=\sum_{j=0}^{n-3}h^i(Y,p_n-M+jL)\qquad(i=0,1).
\]
Each of these $n-2$ line bundles has degree $-4$, hence
$h^0=0$ and $h^1=5$ by Riemann--Roch. Thus
\[
 h^0(C_n)=2,\qquad h^1(C_n)=2+5(n-2)=5n-8.
\]

\textup{(2)} Suppose that $\rho(V)=2$. The effective nef
classes $f^*S$ and $f^*F$ have square zero and intersection
number two. Thus they generate both $\NE(V)$ and $\Nef(V)$.
If $L$ has order $m$, the two extreme monomials generate
$\OO_X(mS)$. As $F$ is semiample, so are both pullbacks.
Corollary~\ref{cor:movable} gives the BCP. The converse follows from \textup{(1)}.

For very general $R$, we have $\rho(V)=2$ by
Lemma~\ref{lem:cover-rank}. By Bertini's theorem, $R$ meets
$S$ and a general fiber $F$ transversely. Thus $f^*S$ and
$f^*F$ are smooth curves, since the corresponding double
covers have nonempty simple branch divisors.
\end{proof}

\subsection{Families of double covers with constant Picard number}
\label{sec:families}

Lemma~\ref{lem:cover-rank} gives $\rho(V)=2$ for fixed $L$
and very general $R$. As $L$ varies over a curve, we must
avoid all the Noether--Lefschetz loci simultaneously.
The following rank estimate in the branch directions will
show that each of these loci has codimension at least two.

\begin{lemma}\label{lem:branch-rank}
Let $R\in|2B|$ be any smooth divisor and let $\Phi_R$ be as in
the proof of Lemma~\ref{lem:cover-rank}.
Put $D=2B$, $H=K_X+B$ and $W=H^{1,1}(V)^-$. For every nonzero
$\lambda\in W^\vee$, the bilinear form
\[
 H^0(X,D)\times H^0(X,H)\longrightarrow\bC,\qquad
 (s,w)\longmapsto\lambda\bigl(\Phi_R(s\otimes w)\bigr)
\]
has rank at least two.
\end{lemma}

\begin{proof}
By Step~2 of the proof of Lemma~\ref{lem:cover-rank}, $\Phi_R$
is surjective, so the form is nonzero. Suppose it has rank one
and put $\ell(t)=\lambda(\delta_H(t|_R))$ for $t\in H^0(X,D+H)$.
Then there is a hyperplane $U\subset H^0(X,H)$ such that
$\ell$ vanishes on $U\cdot H^0(X,D)$, the span of the products.

Suppose first that $U$ is base point free. Three general sections
of $U$ have no common zero on $X$. Their Koszul resolution,
twisted by $D+H$, is
\[
 0\to\OO_X(D-2H)\to\OO_X(D-H)^{\oplus3}
 \to\OO_X(D)^{\oplus3}\to\OO_X(D+H)\to0.
\]
We have $H^1(X,D-H)=0$, since $D-H=B-K_X$ has fiber degree
five and its direct image splits into line bundles of degree
three on $Y$. Also $h^2(D-2H)=h^0(3K_X)=0$ since
$K_X\cdot F=-2$. Hence $U\cdot H^0(X,D)=H^0(X,D+H)$,
a contradiction.

Suppose next that $p$ is a base point of $U$. Since $H$ is
globally generated, $U=H^0(X,\mathcal I_p(H))$. We claim that
\[
 U\cdot H^0(X,D)=H^0(X,\mathcal I_p(D+H)).
\]
Let $F$ be the fiber through $p$. As in the proof of
Lemma~\ref{lem:cover-rank}, the base point free pencil trick
gives
\[
 H^0(X,H-F)\cdot H^0(X,D)=H^0(X,D+H-F),
\]
since the coefficient bundles now have degrees six and ten.
Thus the products contain all sections vanishing on $F$.
The restriction maps for $H$ and $D$ are surjective on $F$,
since their coefficient bundles are globally generated.
On $F\simeq\bP^1$, every form of degree seven vanishing at $p$
is divisible by the linear form vanishing there. This proves
the claim.

It follows that $\ell$ is a nonzero multiple of evaluation at
$p$ in a local trivialization. Since $\ell$ vanishes on all
products of the branch equation with sections of $H$ and $H$
is globally generated, we have $p\in R$. Now
$T_X(H)\simeq\Omega_X^1(B)$ is globally generated. Indeed,
both outer terms of the twisted cotangent sequence in the proof
of Lemma~\ref{lem:cover-rank} are globally generated and the first
has vanishing $H^1$. By \eqref{eq:cover-log} twisted by $H$,
we can therefore choose a section of $T_X(H)$ whose image in
$H^0(R,\OO_R(D+H))$ is nonzero at $p$. This image lifts to
$t\in H^0(X,D+H)$ since $H^1(X,H)=0$. But $\delta_H(t|_R)=0$
by exactness, contradicting $\ell(t)\ne0$.
\end{proof}

\begin{proof}[Proof of Corollary~\ref{cor:family}]
The genus two curve $Y$ with affine equation $v^2=u^6-1$ admits
a double cover of $w^2=t^3-1$ via $(u,v)\mapsto(u^2,v)$. Since
pullback followed by the norm is multiplication by two, the image
of pullback is an elliptic curve $A\subseteq\Pic^0(Y)$. Let $L_a$
represent $a\in A$.

Fix $M\in\Pic^5(Y)$ and let $\mathcal P$ be the restriction of
a Poincar\'e bundle to $Y\times A$. Put
\[
 p\colon\mathcal X=\bP_{Y\times A}(\OO\oplus\mathcal P)\to Y\times A,
 \qquad \mathcal B=\OO_p(3)\otimes p_Y^*M,
\]
where $p_Y$ and $q$ denote the projections of $\mathcal X$ to $Y$
and $A$, respectively. On $X_a=q^{-1}(a)$ we have
$B_a=3S_a+\pi_a^*M$. Since each $2M+iL_a$ has degree ten,
the projective bundle formula and base change give a vector
bundle $\mathcal W=q_*(\mathcal B^{\otimes2})$ of rank $63$ with
\[
 \mathcal W_a=H^0(X_a,2B_a)=\bigoplus_{i=0}^6 H^0(Y,2M+iL_a).
\]
Twisting $\mathcal B$ by a line bundle from $A$ leaves the
fiberwise linear systems unchanged. Choose a line bundle $N$ on $A$ so that
$\mathcal W\otimes N^{\otimes2}$ is globally generated.
Put $\mathcal D=\mathcal B\otimes q^*N$ and write
\[
 \mathcal E=q_*(\mathcal D^{\otimes2})
 =\mathcal W\otimes N^{\otimes2},\qquad
 P=H^0(A,\mathcal E)=H^0(\mathcal X,\mathcal D^{\otimes2}).
\]
Let $Z$ be the open subset of the total space of $\mathcal E$
parametrizing nonzero sections with smooth zero divisor. The
tautological section on $\mathcal X\times_A Z$ defines a family
of double covers over $Z$.

We claim that the locus in $Z$ where the Picard number exceeds
two is a countable union of closed algebraic subsets of
codimension at least two. Indeed, the invariant divisor classes
have rank two by the proof of Lemma~\ref{lem:cover-rank}.
By the Lefschetz $(1,1)$-theorem, a jump occurs precisely when
a nonzero rational anti-invariant class $\gamma$ is of type
$(1,1)$. Extend $\gamma$ locally as a flat section. Its Hodge
locus is cut out by its pairings with a local frame of holomorphic
two-forms. At a point of this locus, the differential of these
equations in the branch directions is, up to sign,
\[
 H^0(X,2B)\longrightarrow H^0(X,H)^\vee,\qquad
 s\longmapsto\bigl(w\mapsto
 \langle\gamma,\Phi_R(s\otimes w)\rangle\bigr),
\]
where we use the notation of Lemma~\ref{lem:branch-rank} on
the fiber. Since the intersection form on $H^{1,1}(V)^-$ is
nondegenerate, pairing with $\gamma$ gives a nonzero functional.
The differential therefore has rank at least two by
Lemma~\ref{lem:branch-rank}. The claim follows from the
algebraicity of Hodge loci~\cite{CDK}.

Let $Z_i$ be the closed subsets in the claim. Since $\mathcal E$
is globally generated, the evaluation map
$P\times A\to\operatorname{Tot}(\mathcal E)$ is smooth and
surjective. As $\dim A=1$, the inverse image of each $Z_i$ has
dimension at most $\dim P-1$. Its projection to $P$ therefore
has proper closure. For each $a\in A_{\mathrm{tors}}$, the
sections whose value at $a$ lies outside $Z$ also form a proper
closed subset of $P$ by Bertini. Since $\bC$ is uncountable, we
can choose a section avoiding all these subsets. Its inverse
image $U$ of $Z$ contains $A_{\mathrm{tors}}$, and the induced
smooth projective family $\mathcal V\to U$ has Picard number two
on every fiber.

The classes of $f_a^*S_a$ and $f_a^*F_a$ are effective and nef,
with intersection matrix
$\left(\begin{smallmatrix}0&2\\2&0\end{smallmatrix}\right)$.
Thus both cones are the positive quadrant in these bases.
By Theorem~\ref{thm:cover}\textup{(2)}, the BCP locus is precisely
$A_{\mathrm{tors}}$. It is analytically dense in $U$ and, being
countably infinite, is not constructible.
\end{proof}

\subsection{A family over a complete elliptic curve}
\label{sec:complete-family}

In Corollary~\ref{cor:family} we restrict the base to the open
set where the branch divisors are smooth. For ruled surfaces
we can take the base to be complete. The example also shows
why the simplicity hypothesis in Theorem~\ref{thm:ruled}\textup{(2)}
is needed in genus three.

\begin{example}\label{ex:genus-three}
Let $Y$ and $E$ be the smooth projective models of $y^2=x^8-1$
and $y^2=t^4-1$, respectively. The map $(x,y)\mapsto(x^2,y)$
induces a double cover $f\colon Y\to E$ of an elliptic curve
by a curve of genus three. Put $J=\Pic^0(Y)$ and
$A=f^*\Pic^0(E)\subset J$. There exists a point
$\tau\in J[2]\setminus A$ such that the ruled surfaces
\[
 X_a=\bP_Y(\OO_Y\oplus L_a),\qquad L_a=\tau+a,\quad a\in A,
\]
satisfy the BCP precisely for $a\in A_{\mathrm{tors}}$.
They form a smooth projective family by restricting a Poincar\'e
bundle to $Y\times(\tau+A)$ and identifying $\tau+A$ with $A$.
Every fiber has Picard number two and irregularity three.
\end{example}

\begin{proof}
Let $\sigma$ be the involution of $f$, $\iota$ the hyperelliptic
involution of $Y$ and $H$ the hyperelliptic pencil. Write
$f_*\OO_Y=\OO_E\oplus\eta^{-1}$. Then $\deg\eta=2$ and
$f^*\eta=K_Y=2H$. Choose $B_0\in\Pic^1(E)$ with $2B_0=\eta$ and
put $\tau=f^*B_0-H$. Thus $2\tau=0$. For every $D\in\Pic^1(E)$,
the projection formula gives $h^0(Y,f^*D)=1$. Since $h^0(Y,H)=2$,
we have $\tau\notin A$.

We claim that $(Y-Y)\cap A=\{0\}$, where we identify $Y$ with
its Abel image in $J$. Indeed, if $v-u\in A$ for $u,v\in Y$,
then $v+\sigma u\sim f^*D$ for some $D\in\Pic^1(E)$, since
$u+\sigma u=f^*(f(u))$. The unique member of $|f^*D|$ is a
fiber of $f$. As it contains $\sigma u$, it equals $u+\sigma u$,
so $v=u$.

If $a$ is torsion, so is $L_a$, and Theorem~\ref{thm:ruled}\textup{(1)}
applies. Otherwise put $L=L_a$. The even multiples of $L$ lie
in $A$ and the odd multiples in $\tau+A=f^*\Pic^1(E)-H$.
Thus for every positive odd integer $n$ we have
\[
 nL=q+\sigma q-H=q-p\quad\text{in }J
\]
for some $q\in Y$ and $p=\iota\sigma q\ne q$. As in
Section~\ref{sec:ruled}, we obtain a smooth ample curve
$C_n\in|nS+\pi^*p|$. A nonzero intermediate summand in
\eqref{eq:ruled-h0h1} would give $r\in Y$ with $r-p=jL$ for
some $0<j<n$. If $j$ is even, $r-p=jL\in A\setminus\{0\}$.
If $j$ is odd, $r-q=(j-n)L\in A\setminus\{0\}$. Either case
contradicts $(Y-Y)\cap A=\{0\}$. Hence \eqref{eq:ruled-h0h1}
and \eqref{eq:ruled-RR} give
\[
 h^0(C_n)=2,\qquad h^1(C_n)=n+3.\qedhere
\]
\end{proof}

\end{document}